\documentclass[reqno]{amsart}
\usepackage{graphicx}
\usepackage{amsmath,dsfont}
\usepackage{amssymb}
\usepackage{xcolor}
\usepackage{mathtools}
\usepackage{colortbl}
\usepackage{tikz}
\usepackage{hf-tikz}
\usepackage{makecell}
\usepackage{mathrsfs}
\usepackage{enumerate}
\usepackage{chngcntr}
\usepackage{enumitem}
\usepackage[hidelinks]{hyperref}

\newtheorem{theorem}{Theorem}
\newtheorem*{theorem*}{Theorem}
\numberwithin{theorem}{section}

\newtheorem{prop}{Proposition}[section]

\newtheorem{remark}{Remark}[section]

\newtheorem{corollary}[theorem]{Corollary}

\numberwithin{equation}{section}

\newcommand{\R}{\mathbb{R}}

\DeclarePairedDelimiter\abs{\lvert}{\rvert}
\DeclarePairedDelimiter\norm{\lVert}{\rVert}
\DeclarePairedDelimiter\inner{\langle}{\rangle}

\makeatletter
\let\oldabs\abs
\def\abs{\@ifstar{\oldabs}{\oldabs*}}
\let\oldnorm\norm
\def\norm{\@ifstar{\oldnorm}{\oldnorm*}}
\let\oldinner\inner
\def\inner{\@ifstar{\oldinner}{\oldinner*}}
\makeatother

\def\T{\mathbb{T}}

\title[Sharp Kakeya--Nikodym bounds]
{Sharp Kakeya--Nikodym bounds for eigenfunctions
via Mizohata--Takeuchi estimates}

\author{Diankun Liu}
\address{School of Mathematical Sciences, Zhejiang University,
Hangzhou 310058, China}
\email{liudiankun5@gmail.com}

\author{Yakun Xi}
\address{School of Mathematical Sciences, Zhejiang University,
Hangzhou 310058, China}
\email{yakunxi@zju.edu.cn}

\begin{document}

\begin{abstract}
We prove, up to a $\lambda^\varepsilon$ loss, the full range of sharp
Kakeya--Nikodym estimates for Laplace eigenfunctions on compact
Riemannian manifolds of dimension $n\geq3$. As a consequence we obtain improved $L^p$
bounds for Hecke--Maass forms on compact arithmetic
hyperbolic manifolds. 
The proof is based on a variable coefficient version of the
Mizohata--Takeuchi type estimate of Carbery, Iliopoulou and Wang.
\end{abstract}

\maketitle

\section{Introduction}\label{sec:endpoint}

Let $(M,g)$ be a compact Riemannian manifold of dimension $n\geq2$
without boundary and $\Delta_g$ the Laplace--Beltrami operator. Let
$e_\lambda$ be an eigenfunction, i.e.,
\[
 -\Delta_g e_\lambda=\lambda^2 e_\lambda,\qquad \lambda\geq1.
\]
For $p>2$, the $L^p$ norms of $e_\lambda$ measure its concentration
on small sets.
By a classical result of Sogge \cite{Sogge1988},
\begin{equation}\label{eq:sogge}
  \norm{e_\lambda}_{L^p(M)}
  \lesssim \lambda^{\sigma(p)}\norm{e_\lambda}_{L^2(M)},
  \qquad 2\leq p\leq\infty,
\end{equation}
where, with $p_c=\frac{2(n+1)}{n-1}$,
\[
 \sigma(p)=
 \begin{cases}
   \dfrac{n-1}{2}\left(\dfrac{1}{2}-\dfrac{1}{p}\right),
       & 2\leq p\leq p_c,\\[6pt]
   \dfrac{n-1}{2}-\dfrac{n}{p},&p_c\leq p\leq\infty.
 \end{cases}
\]
An approach to improving \eqref{eq:sogge} for $2<p<p_c$, going
back to Bourgain \cite{Bou}, is to bound $\norm{e_\lambda}_p$ in terms of
the Kakeya--Nikodym norm (see \cite{SogKN,BSaverages,BS,BShigh}). Let $\Pi$ be the collection
of unit length geodesic segments in $M$ and $T_a(\gamma)$ the
$a$-neighborhood of $\gamma\in\Pi$. We use the normalization
\begin{equation}\label{eq:kn}
 \norm{u}_{\mathrm{KN}(\lambda)}
 =\left(\sup_{\gamma\in\Pi}\lambda^{\frac{n-1}{2}}
     \int_{T_{\lambda^{-\frac{1}{2}}}(\gamma)} |u|^2\,dV_g\right)^{\frac{1}{2}}.
\end{equation}
The main result of this paper gives the full range of sharp
Kakeya--Nikodym estimates in all dimensions $n\geq3$, up to a
$\lambda^\varepsilon$ loss.

\begin{theorem}\label{thm:endpoint}
Let $(M,g)$ and $e_\lambda$ be as above. If
\[
 \frac{2n}{n-1}\leq p\leq \frac{2(n+1)}{n-1},
\]
then for every $\varepsilon>0$ we have
\begin{equation}\label{eq:endpoint}
 \norm{e_\lambda}_{L^p(M)}\lesssim_\varepsilon
 \lambda^{\frac{n-1}{2}-\frac{n}{p}+\varepsilon}
 \norm{e_\lambda}_{L^2(M)}^{2-\frac{2(n+1)}{p(n-1)}}
 \norm{e_\lambda}_{\mathrm{KN}(\lambda)}^{\frac{2(n+1)}{p(n-1)}-1}.
\end{equation}
\end{theorem}

To see that the lower endpoint $p_\star=\frac{2n}{n-1}$ is sharp,
take $e_\lambda(x)=e^{i\langle x,\xi\rangle}$ on the flat torus
$\T^n$, with $\xi\in\mathbb Z^n$ and $\lambda=\abs{\xi}$. All three
norms in \eqref{eq:endpoint} are comparable to one, so we must have
$\frac{n-1}{2}-\frac{n}{p}\geq0$.

Although the range of exponents in Theorem \ref{thm:endpoint}
is optimal, one may still ask whether the dependence on the
Kakeya--Nikodym norm can be improved within this range.
To see this, observe that \eqref{eq:endpoint} can be rewritten
as
\[
 \norm{e_\lambda}_{L^p(M)}
 \lesssim_\varepsilon\lambda^{\sigma(p)+\varepsilon}
 \norm{e_\lambda}_2^{1-\beta_0(p)}
 \left(\lambda^{-\frac{n-1}{4}}
 \norm{e_\lambda}_{\mathrm{KN}(\lambda)}\right)^{\beta_0(p)}
\]
with $\beta_0(p)=\frac{2(n+1)}{p(n-1)}-1$.
Since
$\lambda^{-\frac{n-1}{4}}
\norm{e_\lambda}_{\mathrm{KN}(\lambda)}
\leq\norm{e_\lambda}_2$,
a larger value of $\beta_0(p)$ gives a stronger estimate.
Our argument in fact yields the following refinement.

\begin{figure}[ht]
\centering
\begin{tikzpicture}[
    x=7.5cm, y=3.85cm, font=\small, >=stealth,
    original/.style={line width=.9pt, dash pattern=on 4pt off 2pt},
    refined/.style={line width=1.1pt, line join=round},
    guide/.style={densely dotted, thin}]
  \def\knDim{6}
  \coordinate (O) at (0,0);
  \coordinate (C) at (.16,0);
  \coordinate (P) at ({.16+2/(\knDim+3)},1);
  \coordinate (S) at ({.16+(\knDim-1)/(2*\knDim)},
                     {(\knDim+3)/(2*\knDim)});
  \coordinate (E) at (1.16,0);

  \foreach \pt in {P,S}
    \draw[guide] (O |- \pt) -- (\pt) -- (\pt |- O);

  \draw[->] (O) -- (0,1.15) node[above] {$\beta(p)$};
  \draw[->] (O) -- (1.24,0) node[right] {$\frac{1}{p}$};

  \node[left=2pt] at (O) {$0$};
  \node[left=2pt] at (O |- P) {$\dfrac{2}{n+3}$};
  \node[left=2pt] at (O |- S) {$\dfrac{1}{n}$};
  \foreach \pt/\den in {C/p_c,P/p_0,S/p_\star,E/2}
    \draw (\pt |- O) -- ++(0,-.025)
      node[below=1pt] {$\dfrac{1}{\den}$};

  \draw[original] (C) -- (S);
  \draw[refined] (C) -- (P) -- (E);
  \foreach \pt in {C,P,S,E}
    \fill (\pt) circle (1.6pt);

  \draw[original] (.79,1.02) -- (.91,1.02)
    node[right=3pt] {Theorem \ref{thm:endpoint}};
  \draw[refined] (.79,.875) -- (.91,.875)
    node[right=3pt] {Theorem \ref{thm:stronger}};
\end{tikzpicture}
\caption{Comparison of the exponents of the Kakeya--Nikodym
norm in Theorems \ref{thm:endpoint} and \ref{thm:stronger}
for $n\geq4$.}
\label{fig:kn-exponents}
\end{figure}
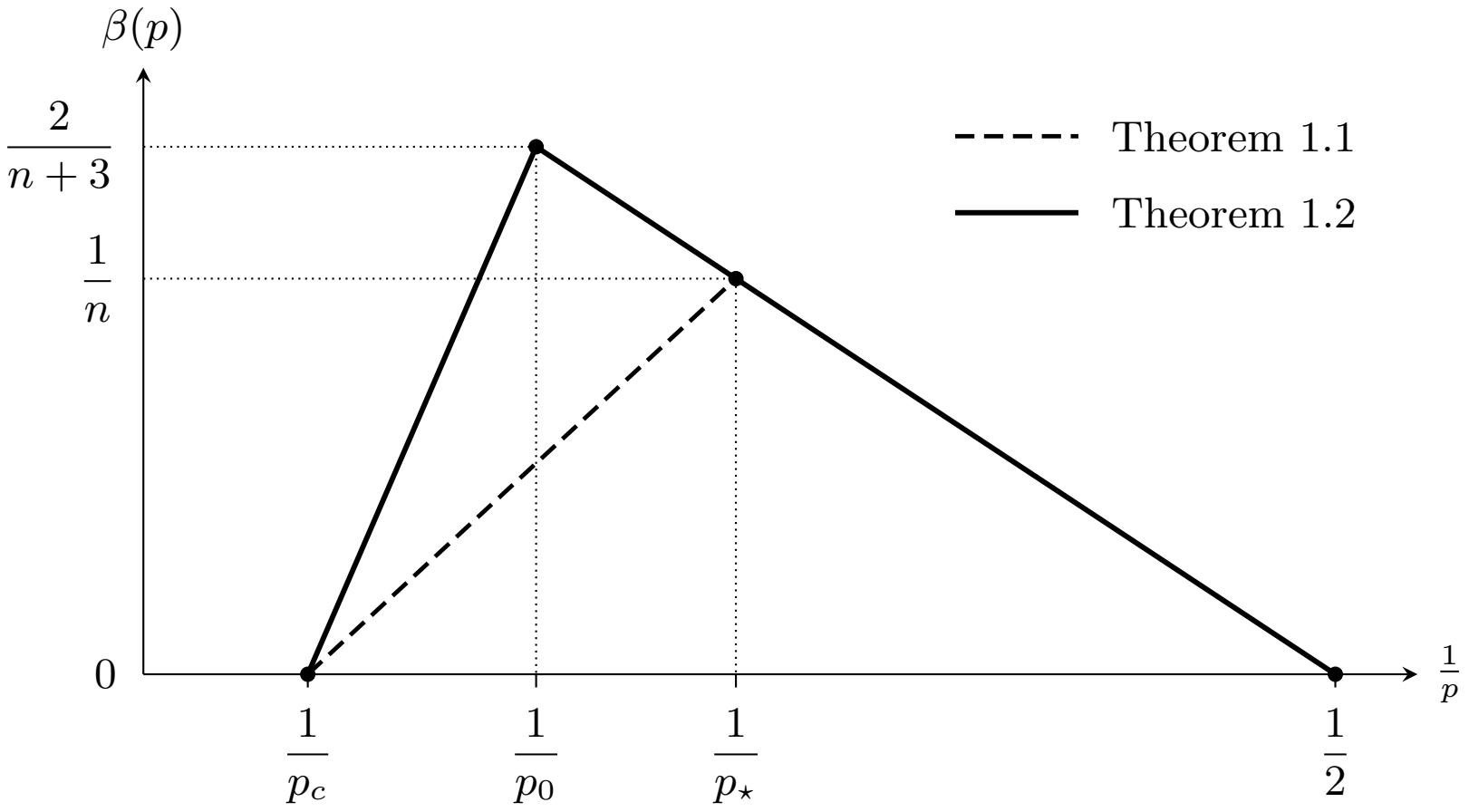

\begin{theorem}\label{thm:stronger}
Let $n\geq3$ and $p_0=\frac{2(n+3)}{n+1}$.
For $2\leq p\leq p_c$ and every $\varepsilon>0$, we have
\begin{equation}\label{eq:stronger}
 \norm{e_\lambda}_{L^p(M)}
 \lesssim_\varepsilon \lambda^{\sigma(p)+\varepsilon}
 \norm{e_\lambda}_2^{1-\beta(p)}
 \left(\lambda^{-\frac{n-1}{4}}
 \norm{e_\lambda}_{\mathrm{KN}(\lambda)}\right)^{\beta(p)},
\end{equation}
where
\[
 \beta(p)=
 \begin{cases}
  1-\dfrac{2}{p}, & 2\leq p\leq p_0,\\[6pt]
  \dfrac{n+1}{p}-\dfrac{n-1}{2}, & p_0\leq p\leq p_c.
 \end{cases}
\]
\end{theorem}

In particular, for $2\leq p\leq p_0$, \eqref{eq:stronger}
reduces to
\begin{equation}\label{eq:stronger-low}
 \norm{e_\lambda}_{L^p(M)}
 \lesssim_\varepsilon \lambda^\varepsilon
 \norm{e_\lambda}_2^{\frac{2}{p}}
 \norm{e_\lambda}_{\mathrm{KN}(\lambda)}^{1-\frac{2}{p}}.
\end{equation}
{Considering the plane wave example on $\T^n$, we see that \eqref{eq:stronger} requires
\[
 \sigma(p)-\frac{n-1}{4}\beta(p)\geq0.
\]
We have equality for $2\leq p\leq p_0$, so the power of the
Kakeya--Nikodym norm in \eqref{eq:stronger-low} is best possible.

For $n\geq3$ we have $p_\star\leq p_0$. Interpolating
\eqref{eq:stronger-low} at $p_\star$ with \eqref{eq:sogge} at $p_c$
gives Theorem~\ref{thm:endpoint}. When $n=3$, $p_\star$ coincides with $p_0$.
For $n\geq4$ we have $\beta(p)>\beta_0(p)$ throughout
$p_\star<p<p_c$ (see Figure~\ref{fig:kn-exponents}).}

\subsection{Previous results}
Recall that on the round sphere $S^n$, \eqref{eq:sogge} is saturated
by the zonal harmonics for $p\geq p_c$ and by the highest weight
spherical harmonics for $2<p\leq p_c$. The former peak at two points,
while the latter concentrate in a $\lambda^{-\frac{1}{2}}$-neighborhood of a
great circle. In particular, the highest weight spherical harmonics
saturate the trivial bound
\[
 \norm{e_\lambda}_{\mathrm{KN}(\lambda)}
 \lesssim \lambda^{\frac{n-1}{4}}\norm{e_\lambda}_2.
\]
Substituting this in \eqref{eq:endpoint} gives \eqref{eq:sogge}
up to a factor of $\lambda^\varepsilon$. Thus, for
$p_\star\leq p<p_c$, a power saving in the Kakeya--Nikodym norm
leads to one in the $L^p$ norm.

A natural question is whether one can improve \eqref{eq:sogge}
under suitable geometric assumptions on $M$. On manifolds of
nonpositive curvature, Hassell and Tacy \cite{HT} obtained a
$(\log\lambda)^{-\frac{1}{2}}$ improvement for $p>p_c$. For $2<p<p_c$,
Blair and Sogge \cite{BSTop} obtained a gain of a power of
$\log\lambda$ by estimating the Kakeya--Nikodym norm.

On surfaces Bourgain \cite{Bou} first related the $L^4$ norm of
an eigenfunction to the $L^2$ norm of its restriction to geodesics.
By passing from geodesics to tubes, Sogge \cite{SogKN} showed that for a sequence of $L^2$-normalized eigenfunctions and
any fixed $2<p<p_c$,
\[
 \norm{e_\lambda}_p=o(\lambda^{\sigma(p)})
 \quad\Longleftrightarrow\quad
 \norm{e_\lambda}_{\mathrm{KN}(\lambda)}
     =o(\lambda^{\frac{n-1}{4}}).
\]
Blair and Sogge \cite{BSaverages} extended this result to higher
dimensions.

Of particular interest to us are the refined estimates of
Blair and Sogge. In dimension two they showed in
\cite[Theorem~1.1]{BS} that
\begin{equation}\label{eq:BS}
 \norm{e_\lambda}_4\lesssim_\varepsilon
 \lambda^\varepsilon\norm{e_\lambda}_2^{\frac{1}{2}}
 \norm{e_\lambda}_{\mathrm{KN}(\lambda)}^{\frac{1}{2}}.
\end{equation}
This and Sogge's $L^6$ estimate give Theorem~\ref{thm:endpoint}
for $n=2$. In higher dimensions Blair and Sogge
\cite[Theorem~1.1]{BShigh} proved \eqref{eq:endpoint} without the
$\lambda^\varepsilon$ loss for
\[
 \frac{2(n+2)}{n}<p<\frac{2(n+1)}{n-1}.
\]

The proofs in \cite{BS,BShigh} in fact give stronger estimates
involving microlocal Kakeya--Nikodym norms. Let us briefly recall
the definition used in \cite[Section~2.2]{GWX}. Locally a geodesic
is determined by its intersection $v$ with a fixed transversal and
its direction $\theta$ there. If $Q^s_{\theta,v}$ denotes a
microlocal cutoff to an $s$-neighborhood of $(\theta,v)$ in these
coordinates, one sets
\[
 \norm{f}_{\mathrm{MKN}(\lambda)}
 =\sup_{\lambda^{-\frac{1}{2}+\varepsilon_0}\leq s\leq 1}
 \sup_{\theta,v}s^{-\frac{n-1}{2}}
 \norm{Q^s_{\theta,v}f}_{L^2(M)}.
\]
Here we have suppressed a finite partition of unity, and $s$ runs
over dyadic numbers with $\varepsilon_0>0$ sufficiently small.
By the $L^2$ boundedness and the support properties of the cutoffs,
\[
 \norm{e_\lambda}_{\mathrm{MKN}(\lambda)}
 \lesssim\norm{e_\lambda}_{\mathrm{KN}(\lambda)}.
\]
In particular, Blair and Sogge \cite[Theorem~2.1]{BS} proved
\eqref{eq:BS} with $\mathrm{KN}(\lambda)$ replaced by
$\mathrm{MKN}(\lambda)$.

Recently Gao, Wu and Xi \cite[Theorem~1.2]{GWX} proved that for
$n\geq3$ and
\begin{equation}\label{eq:GWXrange}
 \frac{2(3n+1)}{3n-3}\leq p\leq\frac{2(n+1)}{n-1},
\end{equation}
the approximate spectral projector $\chi_\lambda$ defined in
Section~\ref{sec:weighted} satisfies
\begin{equation}\label{eq:GWX}
 \norm{\chi_\lambda f}_{L^p(M)}\lesssim_\varepsilon
 \lambda^{\frac{n-1}{2}-\frac{n}{p}+\varepsilon}
 \norm{f}_{L^2(M)}^{2-\frac{2(n+1)}{p(n-1)}}
 \norm{f}_{\mathrm{MKN}(\lambda)}^{\frac{2(n+1)}{p(n-1)}-1}.
\end{equation}
Taking $f=e_\lambda$ gives \eqref{eq:endpoint} in the range
\eqref{eq:GWXrange}. On manifolds of constant sectional curvature, they \cite[Theorem 1.1]{GWX} introduced
an anisotropic microlocal Kakeya--Nikodym norm and obtained
\eqref{eq:endpoint} for the larger range
\[
 \frac{2(3n+2)}{3n-2}\leq p\leq\frac{2(n+1)}{n-1}.
\]

On general manifolds the range \eqref{eq:GWXrange} is sharp for the
microlocal Kakeya--Nikodym estimate \eqref{eq:GWX}. Extending
\eqref{eq:GWX} to smaller $p$ for arbitrary $f$ would contradict
the sharpness of the $L^q\to L^p$ bounds for $\chi_\lambda$
(see \cite[Remark~1.2]{GWX}).

\subsection{Outline of the proof}
We bypass the microlocal norm by proving a weighted $L^2$
restriction estimate for $\chi_\lambda$. Since
$\chi_\lambda e_\lambda=e_\lambda$, we have
\[
 \norm{e_\lambda}_{L^p(M)}^p
 =\int_M\abs{\chi_\lambda e_\lambda}^2w\,dV_g,
 \qquad w=\abs{e_\lambda}^{p-2}.
\]
The idea of using the variable coefficient Mizohata--Takeuchi
estimates to obtain Kakeya--Nikodym bounds on Riemannian
surfaces was first suggested by Gao, Miao and Xi
\cite[Remark 5]{GMX}.

Recall that for the Fourier extension operator associated
with the sphere, Carbery, Iliopoulou and Wang
\cite[Theorem 1.2]{CIW} proved that
\[
 \int_{B_R}\abs{\widehat{f\,d\sigma}}^2 w\,dx
 \lesssim_\varepsilon R^\varepsilon\norm{f}_{L^2(S^{n-1})}^2
 \sup_T\left(\int_T w^{\frac{n+1}{2}}\,dx\right)^{\frac{2}{n+1}},
\]
where $R\geq1$, $d\sigma$ is surface measure, $w\geq0$,
and the supremum is taken over tubes of dimensions
$R^{\frac{1}{2}}\times\cdots\times R^{\frac{1}{2}}\times R$.
Proposition \ref{prop:weighted} is the variable coefficient
analogue of this result for $\chi_\lambda$, with $T$
replaced, after rescaling, by
$T_{\lambda^{-\frac{1}{2}}}(\gamma)$.

{The power of $w$ in \eqref{eq:weighted} determines $p_0$. 
Indeed, to recover the $L^2$ mass of $e_\lambda$ in a tube we 
take $p=2+\frac{4}{n+1}=p_0$. With the normalization in \eqref{eq:kn},
the last factor in \eqref{eq:weighted} is then
$\norm{e_\lambda}_{\mathrm{KN}(\lambda)}^{\frac{4}{n+1}}$.
Taking the $p_0$-th root gives \eqref{eq:stronger-low} at $p_0$.
The two ranges in Theorem~\ref{thm:stronger} follow by interpolation
with the $L^2$ bound and with \eqref{eq:sogge} at $p_c$, respectively.

To prove Proposition \ref{prop:weighted}, we follow
the argument of \cite[Theorem 4.1]{CIW} in the variable coefficient setting
of \cite[Section 2]{GWX}.
We use H\"older's inequality to separate the wave packet sum
from the weight. 
The incidence factor from refined decoupling cancels with the one in the estimate for the weight.}

\subsection{Application to Hecke--Maass forms}
For $n=3$ and $p=3$, \eqref{eq:endpoint} reads
\begin{equation}\label{eq:L3}
 \norm{e_\lambda}_3\lesssim_\varepsilon\lambda^\varepsilon
 \norm{e_\lambda}_2^{\frac{2}{3}}
 \norm{e_\lambda}_{\mathrm{KN}(\lambda)}^{\frac{1}{3}}.
\end{equation}

Let us recall a result of Hou \cite{Hou}. As in that paper, let
\[
 M=\Gamma\backslash\mathbb H^3,\qquad
 \mathbb H^3=\mathrm{SL}(2,\mathbb C)/\mathrm{SU}(2),
\]
where $\Gamma$ is a torsion-free cocompact arithmetic congruence
lattice arising from a quaternion division algebra over a number
field with one complex place. A Laplace eigenfunction on $M$
which is also an eigenfunction of all the unramified Hecke
operators is called a Hecke--Maass form. Let $\psi_\lambda$ be
such a form with
\[
 -\Delta_g\psi_\lambda=\lambda^2\psi_\lambda,\qquad
 \norm{\psi_\lambda}_{L^2(M)}=1.
\]
By the method of arithmetic amplification, Hou
\cite[Theorem~1.2]{Hou} showed that
\begin{equation}\label{eq:Hou}
 \sup_{\gamma\in\Pi}
 \norm{\psi_\lambda}_{L^2(T_{\lambda^{-\frac{1}{2}}}(\gamma))}
 \lesssim_\varepsilon\lambda^{-\frac{1}{20}+\varepsilon}.
\end{equation}
Combining \eqref{eq:L3} and \eqref{eq:Hou} gives the following.

\begin{corollary}\label{cor:hecke}
Let $\psi_\lambda$ be as above. For every $\varepsilon>0$ we have
\[
 \norm{\psi_\lambda}_{L^p(M)}
 \lesssim_\varepsilon
 \begin{cases}
 \lambda^{\frac{9}{10}(\frac{1}{2}-\frac{1}{p})+\varepsilon},
       &2<p\leq3,\\[3pt]
 \lambda^{\frac{11}{20}-\frac{6}{5p}+\varepsilon},
       &3\leq p<4.
 \end{cases}
\]
\end{corollary}

In \cite[Corollary~1.1]{GWX} the second bound holds for
$\frac{22}{7}\leq p<4$, and Corollary~\ref{cor:hecke} improves the exponent precisely
when $2<p<\frac{22}{7}$.

Similarly, for the four-dimensional manifolds considered
in \cite{HouU21}, combining \cite[Theorem 1.1]{HouU21}
with Theorem \ref{thm:stronger} gives
\[
 \norm{\psi_\lambda}_{L^p(M)}
 \lesssim_\varepsilon
 \lambda^{\sigma(p)-\frac{\beta(p)}{28}+\varepsilon},
 \qquad 2<p<\frac{10}{3},
\]
improving on \cite[Corollary 1.2]{HouU21}.
Here Theorem \ref{thm:stronger} yields a strictly better
exponent than Theorem \ref{thm:endpoint} for
$\frac{8}{3}<p<\frac{10}{3}$.

For related work on improving $L^p$ bounds for
Hecke--Maass forms on compact arithmetic hyperbolic
surfaces via microlocal Kakeya--Nikodym estimates,
see Hou and Huang \cite{HH26} and the references therein.

\subsection*{Acknowledgments}
This project was supported in part by the National Key R\&D Program of
China No. 2022YFA1007200, the National Natural Science Foundation of
China No. 12571107 and the Zhejiang Provincial Natural Science
Foundation of China No. LR25A010001.

\subsection*{AI usage}
We began this project by discussing with GPT~6.2 Astra whether one
could improve the Kakeya--Nikodym estimates of Gao, Wu and Xi
\cite{GWX} on manifolds of constant sectional curvature. To our
surprise, the model gave an explicit example of a manifold of
nonconstant sectional curvature, namely $S^2\times\mathbb T^{n-2}$, for which the
full range of Kakeya--Nikodym estimates holds. This led us to look
for a proof without any curvature assumptions. In the course of
further discussions with the same model, we realized that a variable
coefficient version of the weighted estimate of Carbery,
Iliopoulou and Wang \cite{CIW} would suffice. We then wrote our
proof as a generalization of the argument in \cite{CIW}.
GPT~6.3 Astra was subsequently used to proofread and polish
the paper.

\subsection*{Notation}
\leavevmode{We write $A\lesssim B$ if $A\leq CB$, where $C$ may depend on
$(M,g)$ but is independent of $\lambda$. We indicate other
dependencies by subscripts.}

\section{A weighted spectral projection estimate}\label{sec:weighted}

Choose $\chi\in\mathcal S(\R)$ with $\chi(0)=1$ and
$\widehat\chi$ supported in a sufficiently short positive-time
interval away from zero. {Set
\[
 \chi_\lambda=\chi\bigl(\lambda-\sqrt{-\Delta_g}\bigr).
\]
Since $\chi(0)=1$, we have $\chi_\lambda e_\lambda=e_\lambda$.}

\begin{prop}\label{prop:weighted}
Let $n\geq3$ and $\lambda\ge1$. For every $\varepsilon>0$, $f\in L^2(M)$ and nonnegative $w\in L^{\frac{n+1}{2}}(M)$, we have
\begin{equation}\label{eq:weighted}
  \int_M\abs{\chi_\lambda f}^2w\,dV_g \lesssim_{\varepsilon,M,g,\chi} \lambda^\varepsilon\norm{f}_{L^2(M)}^2 \sup_{\gamma\in\Pi}\left(\lambda^{\frac{n-1}{2}}\int_{T_{\lambda^{-\frac{1}{2}}}(\gamma)}w^{\frac{n+1}{2}}\,dV_g\right)^{\frac{2}{n+1}}.
\end{equation}
\end{prop}

\begin{proof}
{After a finite partition
of unity, the short-time parametrix for the half-wave group and
stationary phase reduce matters to operators of the form}
\[
  \chi_\lambda f(x)
  =\lambda^{\frac{n-1}{2}}
  \int_M e^{i\lambda d_g(x,y)}
  a_\lambda(x,y)f(y)\,dV_g(y)
  +R_\lambda f(x)=:T_\lambda f(x)+R_\lambda f(x),
\]
where $a_\lambda$ is a uniformly smooth amplitude supported in small coordinate patches away from the diagonal (see \cite[Lemma~5.1.3]{Sogge2017}), and
\[
  \|R_\lambda f\|_{L^\infty(M)}
  \lesssim_N \lambda^{-N}\|f\|_{L^2(M)}
\]
for every $N>0$, and thus is harmless for our purpose.

We set
\[
  T^\lambda f(x)
  =\lambda^{-\frac{n-1}{2}}T_\lambda f\left(\frac{x}{\lambda}\right)
  =\int_M e^{i\lambda d_g(\frac{x}{\lambda},y)}
      a_\lambda(\tfrac{x}{\lambda},y)f(y)\,dV_g(y).
\]
We also write $w_\lambda(x)=w(\frac{x}{\lambda})$ and
$\gamma^\lambda(t)=\lambda\gamma(\frac{t}{\lambda})$ for a geodesic segment
$\gamma\in\Pi$. Thus, the tube $T_{\lambda^{-\frac{1}{2}}}(\gamma)$
is rescaled in local coordinates to a tube of radius $\lambda^{\frac{1}{2}}$ around
$\gamma^\lambda$, whose length is $\lambda$. We take the $x$-support of the amplitude
inside a ball of radius $\frac{1}{2}$.
Since
\[
 \int_M\abs{T_\lambda f}^2w\,dV_g
 \lesssim\lambda^{-1}\int_{B_\lambda}\abs{T^\lambda f}^2w_\lambda\,dx,
\]
it suffices to prove
\begin{equation}\label{eq:rescaled-weighted}
  \int_{B_{\lambda}}\abs{T^\lambda f}^2w_\lambda\,dx
  \lesssim_\varepsilon
  \lambda^\varepsilon\norm{f}_2^2
  \sup_{\gamma\in\Pi}
  \left(
    \int_{T_{\lambda^{\frac{1}{2}}}(\gamma^\lambda)}
    w_\lambda^{\frac{n+1}{2}}\,dx
  \right)^{\frac{2}{n+1}}.
\end{equation}

We use the wave packet decomposition in
\cite[Sections~2.2--2.4]{GWX} with $R=\lambda$ and angular
aperture $\lambda^{-\frac{1}{2}+\kappa}$, where $\kappa>0$ is sufficiently
small depending on $\varepsilon$. We have
\[
 T^\lambda f=\sum_{T\in\mathbb T}T^\lambda f_T+
 O(\lambda^{-\infty})\norm{f}_2,\qquad
 \sum_{T\in\mathbb T}\norm{f_T}_2^2\lesssim\norm{f}_2^2,
\]
where each microlocal piece $T^\lambda f_T$ is essentially  supported in the
$\lambda^{\frac{1}{2}+\kappa}$-neighborhood $T$ of a geodesic segment
of length $\sim\lambda$.

Recall that $p_c=\frac{2(n+1)}{n-1}$. By dyadic pigeonholing, we may work with a family $\mathbb T$
of tubes for which the norms
$\norm{T^\lambda f_T}_{L^{p_c}(w_{B_\lambda})}$ are comparable,
as required in \cite[Theorem~2.1]{GWX}. Here $w_{B_\lambda}$ is
a rapidly decreasing cutoff adapted to $B_\lambda$ with
$w_{B_\lambda}\geq1$ on $B_\lambda$.
Set $F=\sum_{T\in\mathbb T}T^\lambda f_T$.

Let $\mathcal B$ be a finitely overlapping cover of the support
of $F$ by balls $Q\subset B_\lambda$ of radius $\lambda^{\frac{1}{2}}$.
For each $Q\in\mathcal B$, denote
\[
  m(Q):=\#\{T\in\mathbb T:T\cap Q\neq\varnothing\}.
\]
For dyadic $\mu\geq1$, define
\[
  \mathcal B_\mu
  =\{Q\in\mathcal B:\mu\leq m(Q)<2\mu\},
  \qquad
  U_\mu=\bigcup_{Q\in\mathcal B_\mu}Q.
\]
There are $O(\log\lambda)$ nonempty collections $\mathcal B_\mu$.
Also, the balls with $m(Q)=0$ contribute at most
$C_N\lambda^{-N}\norm{f}_2^2\norm{w_\lambda}_{L^{\frac{n+1}{2}}}$
for every $N$, by \cite[Lemma~2.5]{GWX}. Hence we may choose
a dyadic $\mu$ so that
\[
 \int_{B_\lambda}\abs{F(x)}^2w_\lambda(x)\,dx
 \lesssim \log\lambda\int_{U_\mu}\abs{F(x)}^2w_\lambda(x)\,dx
 +C_N\lambda^{-N}\norm{f}_2^2\norm{w_\lambda}_{L^{\frac{n+1}{2}}}.
\]

Consequently, by H\"older's inequality,
\begin{align}
  \int_{B_\lambda}\abs{F(x)}^2w_\lambda(x)\,dx
  \lesssim{}&
  \log\lambda
  \left(
    \int_{U_\mu}\abs{F(x)}^{\frac{2(n+1)}{n-1}}\,dx
  \right)^{\frac{n-1}{n+1}}
  \left(
    \int_{U_\mu}w_\lambda(x)^{\frac{n+1}{2}}\,dx
  \right)^{\frac{2}{n+1}}
  \notag\\
  &+C_N\lambda^{-N}\norm{f}_2^2
  \norm{w_\lambda}_{L^{\frac{n+1}{2}}}.
  \label{eq:holder-Umu}
\end{align}

We now apply the refined decoupling inequality
\cite{GIOW,ILX} in the form stated in \cite[Theorem~2.1]{GWX},
with $R=\lambda$ and $M=C\mu$ for some large absolute constant $C>0$. This gives
\begin{align*}
  \norm{F}_{L^{p_c}(U_\mu)}^2
  &\lesssim_\varepsilon
  \lambda^{\frac{\varepsilon}{2}}\mu^{\frac{2}{n+1}}
  \left(\sum_{T\in\mathbb T}
  \norm{T^\lambda f_T}_{L^{p_c}(w_{B_\lambda})}^{p_c}
  \right)^{\frac{2}{p_c}}\\
  &\lesssim_\varepsilon
  \lambda^{\frac{\varepsilon}{2}}
  \left(\frac{\mu}{\#\mathbb T}\right)^{\frac{2}{n+1}}
  \sum_{T\in\mathbb T}
  \norm{T^\lambda f_T}_{L^{p_c}(w_{B_\lambda})}^2,
\end{align*}
where in the last inequality we have used the comparability of
the $L^{p_c}(w_{B_\lambda})$ norms and the fact that
$\frac{2}{p_c}-1=-\frac{2}{n+1}$. By the Tomas--Stein theorem and almost
orthogonality, we obtain
\begin{equation}\label{eq:refined-Umu}
  \norm{F}_{L^{p_c}(U_\mu)}^2
  \lesssim_\varepsilon
  \lambda^{\frac{\varepsilon}{2}}
  \left(\frac{\mu}{\#\mathbb T}\right)^{\frac{2}{n+1}}
  \norm{f}_2^2.
\end{equation}

On the other hand, since $m(Q)\geq\mu$ on $\mathcal B_\mu$,
\begin{align}
 \mu\int_{U_\mu} w_\lambda(x)^{\frac{n+1}{2}}\,dx
 &\leq\sum_{T\in\mathbb T}
 \sum_{\substack{Q\in\mathcal B_\mu\\T\cap Q\ne\varnothing}}
 \int_Q w_\lambda(x)^{\frac{n+1}{2}}\,dx\notag\\
 &\lesssim\sum_{T\in\mathbb T}\int_{2T}w_\lambda(x)^{\frac{n+1}{2}}\,dx
 \notag\\
 &\leq\#\mathbb T\sup_{T\in\mathbb T}
 \int_{2T}w_\lambda(x)^{\frac{n+1}{2}}\,dx.
 \label{eq:weight-counting}
\end{align}
Here we use the bounded overlap of the balls in $\mathcal B_\mu$
and the fact that $Q\subset 2T$ whenever $Q\cap T\neq\varnothing$.

Combining \eqref{eq:refined-Umu} and
\eqref{eq:weight-counting}, we obtain
\begin{align*}
  &\left(
    \int_{U_\mu}\abs{F(x)}^{p_c}\,dx
  \right)^{\frac{n-1}{n+1}}
  \left(
    \int_{U_\mu}w_\lambda(x)^{\frac{n+1}{2}}\,dx
  \right)^{\frac{2}{n+1}}\\
  &\lesssim_\varepsilon
  \lambda^{\frac{\varepsilon}{2}}
  \left(\frac{\mu}{\#\mathbb T}\right)^{\frac{2}{n+1}}
  \norm{f}_2^2
  \left(
    \frac{\#\mathbb T}{\mu}
    \sup_{T\in\mathbb T}
    \int_{2T}w_\lambda(x)^{\frac{n+1}{2}}\,dx
  \right)^{\frac{2}{n+1}}\\
  &=
  \lambda^{\frac{\varepsilon}{2}}\norm{f}_2^2
  \sup_{T\in\mathbb T}
  \left(
    \int_{2T}w_\lambda(x)^{\frac{n+1}{2}}\,dx
  \right)^{\frac{2}{n+1}}.
\end{align*}
Substituting this estimate into \eqref{eq:holder-Umu}, we obtain
\begin{equation}\label{eq:weighted-packet}
  \int_{B_\lambda}\abs{F(x)}^2w_\lambda(x)\,dx
  \lesssim_\varepsilon
  \lambda^{\frac{\varepsilon}{2}}\log\lambda\,\norm{f}_2^2
  \sup_{T\in\mathbb T}
  \left(
    \int_{2T}w_\lambda(x)^{\frac{n+1}{2}}\,dx
  \right)^{\frac{2}{n+1}},
\end{equation}
up to a rapidly decaying error.

By a standard covering argument, each $2T$ can be covered by
$O(\lambda^{\kappa(n-1)})$ tubes of the form
$T_{\lambda^{\frac{1}{2}}}(\gamma^\lambda)$, $\gamma\in\Pi$.
Thus, summing over the dyadic classes by the triangle inequality
in $L^2(w_\lambda\,dx)$, we obtain \eqref{eq:rescaled-weighted}
from \eqref{eq:weighted-packet}, since
$
 \lambda^{\frac{\varepsilon}{2}+\frac{2\kappa(n-1)}{n+1}}
 (\log\lambda)^3\lesssim_\varepsilon\lambda^\varepsilon 
$ 
for $\kappa$ sufficiently small depending on $\varepsilon$.
\end{proof}
\section{Proof of Theorems \ref{thm:endpoint}
and \ref{thm:stronger}}

As observed in the introduction, it suffices
to prove Theorem \ref{thm:stronger}.

Since $\chi_\lambda e_\lambda=e_\lambda$ and
$p_0-2=\frac{4}{n+1}$, applying Proposition \ref{prop:weighted}
with $f=e_\lambda$ and $w=\abs{e_\lambda}^{\frac{4}{n+1}}$
gives
\begin{align*}
 \norm{e_\lambda}_{L^{p_0}(M)}^{p_0}
 &=\int_M\abs{\chi_\lambda e_\lambda}^2
 \abs{e_\lambda}^{\frac{4}{n+1}}\,dV_g\\
 &\lesssim_\varepsilon \lambda^\varepsilon
 \norm{e_\lambda}_2^2
 \sup_{\gamma\in\Pi}\left(\lambda^{\frac{n-1}{2}}
 \int_{T_{\lambda^{-\frac{1}{2}}}(\gamma)}
 \abs{e_\lambda}^2\,dV_g
 \right)^{\frac{2}{n+1}}\\
 &=\lambda^\varepsilon\norm{e_\lambda}_2^2
 \norm{e_\lambda}_{\mathrm{KN}(\lambda)}^{\frac{4}{n+1}}.
\end{align*}
Taking the $p_0$-th root yields
\begin{equation}\label{eq:kn-endpoint}
 \norm{e_\lambda}_{L^{p_0}(M)}
 \lesssim_\varepsilon\lambda^\varepsilon
 \norm{e_\lambda}_2^{\frac{n+1}{n+3}}
 \norm{e_\lambda}_{\mathrm{KN}(\lambda)}^{\frac{2}{n+3}},
\end{equation}
which is precisely \eqref{eq:stronger} at $p=p_0$.

Interpolating \eqref{eq:kn-endpoint} with the $L^2$ norm
gives \eqref{eq:stronger} for $2\leq p\leq p_0$.
For $p_0\leq p\leq p_c$, we interpolate
\eqref{eq:kn-endpoint} with Sogge's critical estimate
\[
 \norm{e_\lambda}_{L^{p_c}(M)}
 \lesssim\lambda^{\frac{n-1}{2(n+1)}}
 \norm{e_\lambda}_2.
\]
This completes the proof.

{\begin{remark}
The weighted estimate in Proposition~\ref{prop:weighted} also
lends itself naturally to bilinear estimates. Indeed, taking
$f=e_\lambda$ and $w=\abs{e_\mu}^2$ in \eqref{eq:weighted}, we obtain
\[
 \norm{e_\lambda e_\mu}_2
 \lesssim_\varepsilon \lambda^\varepsilon
 \norm{e_\lambda}_2
 \sup_{\gamma\in\Pi}
 \left(\lambda^{\frac{n-1}{2}}
 \int_{T_{\lambda^{-\frac{1}{2}}}(\gamma)}
 \abs{e_\mu}^{n+1}\,dV_g\right)^{\frac{1}{n+1}}.
\]
Bilinear Kakeya--Nikodym estimates of this type were
established on Riemannian surfaces by Miao, Sogge, Xi and
Yang \cite[Theorem 1.1]{MSXY}.\end{remark}}

\bibliographystyle{alpha}
\bibliography{references}

\end{document}